\documentclass[11pt]{article}
\usepackage{amsthm, amsmath, amssymb, amsfonts, url, booktabs, tikz, setspace, fancyhdr, bm}
\usepackage{geometry}
\newcommand{\E}{\mathbb{E}}

\usepackage{hyperref, enumerate}
\usepackage[shortlabels]{enumitem}
\usepackage[english]{babel}
\usepackage[babel]{microtype}
\usepackage[capitalise]{cleveref}
\usepackage{comment}
\usepackage{csquotes}
\usepackage{graphicx}
\usepackage{float}
\usepackage{needspace}
\usepackage{xcolor}
\usepackage{mathtools}
\usepackage{todonotes}
\usetikzlibrary{
  positioning,
  arrows.meta,
  shapes.geometric,
  decorations.pathmorphing,
  decorations.pathreplacing
}

\counterwithin{figure}{section}

\newtheorem{theorem}{Theorem}[section]

\newtheorem{lemma}[theorem]{Lemma}

\newtheorem{claim}[theorem]{Claim}

\newtheorem{question}{Question}
\newtheorem{observation}[theorem]{Observation}

\theoremstyle{definition}
\newtheorem{defn}[theorem]{Definition}
\newtheorem*{defn-non}{Definition}

\newlist{Case}{enumerate}{2}
\setlist[Case,1]{%
    label={\bfseries Case \arabic*.},
    labelindent=1em,labelwidth=1.3cm,labelsep*=1em,leftmargin=!
}
\setlist[Case,2]{%
    label={\bfseries Subcase \arabic{Casei}.\arabic*.},
    labelindent=-1em,labelwidth=1.3cm,labelsep*=1em,leftmargin=!
}

\IfFileExists{bbm.sty}{\usepackage{bbm}}{}

\newcommand{\Int}{\operatorname{Int}}
\newcommand{\Prob}{\mathbb P}

\title{A Linear Bound for Strong Tournament Bipartitions}
\author{Yuzhen Qi\thanks{School of Science, Shandong Jiaotong University, Jinan, China.
Email: \texttt{yzq\_sdu\_edu@163.com}.}}
\hypersetup{pdfauthor={Yuzhen Qi},pdftitle={A Linear Bound for Strong Tournament Bipartitions}}

\begin{document}
\date{}
\begingroup
\makeatletter
\renewcommand{\@fnsymbol}[1]{\ensuremath{\ast}}
\makeatother
\maketitle
\endgroup

\begin{abstract}
For a positive integer \(k\), let \(h(k)\) be the least positive
integer \(m\) such that every strongly \(m\)-connected tournament
\(T\) admits a partition \(V_1,V_2\) of \(V(T)\) for which each of
\(T[V_1]\), \(T[V_2]\) and \(T[V_1,V_2]\) is strongly \(k\)-connected,
where \(T[V_1,V_2]\) is the spanning subdigraph of \(T\) consisting
of all arcs between \(V_1\) and \(V_2\).
In this paper, we show that \(3k\le h(k)\le Ck\) for some absolute
constant \(C\). This answers a question of Gir\~ao and Letzter
[Combinatorica 45 (2025) 34].
We also consider bipartitions with prescribed orders.
For an integer \(t\ge 2\), define \(h_t(k)\) in the same way
as \(h(k)\), with the additional requirement that the orders
of the two parts may be prescribed arbitrarily, provided that
both are at least \(|V(T)|/t\).
We show that \(h_t(k)=\Theta(t(k+\log t))\), where the implicit
constants are absolute.

\end{abstract}

\section{Introduction}

Given a digraph \(G\) and a subset \(U\) of \(V(G)\), we write
\(G[U]\) for the subdigraph of \(G\) induced by \(U\). For two
disjoint subsets \(A,B\) of \(V(G)\), let \(G[A,B]\) be the
subdigraph of \(G\) with vertex set \(A\cup B\) and arc set
consisting of all arcs between \(A\) and \(B\). A digraph is
\emph{strongly connected} if it contains a path from \(x\)
to \(y\) for every ordered pair of distinct vertices \(x,y\).
It is \emph{strongly \(k\)-connected} if it has at least \(k+1\)
vertices and remains strongly connected after the deletion of
any set of at most \(k-1\) vertices. A tournament is a digraph
in which there is precisely one arc between any two distinct
vertices.

Thomassen~\cite{reid(1989)} asked whether, for any positive
integers \(k_1,\ldots,k_s\), there exists an integer
\(f(k_1,\ldots,k_s)\) such that every strongly
\(f(k_1,\ldots,k_s)\)-connected tournament \(T\) admits a
partition \(V_1,\ldots,V_s\) of \(V(T)\) such that \(T[V_i]\)
is strongly \(k_i\)-connected for each \(i\).
K\"uhn, Osthus and Townsend~\cite{KOT} answered this question
affirmatively. For \(k_1=\cdots=k_s=k\), Gir\~ao and
Letzter~\cite{GL} showed that strong \(cks\)-connectivity
suffices for some absolute constant \(c>0\).

For \(s=2\) and \(k_1=k_2=k\), Kim, K\"uhn and
Osthus~\cite{KKO} considered the additional requirement
that \(T[V_1,V_2]\) be strongly \(k\)-connected.
More precisely, let \(h(k)\) be the least positive integer
\(m\) such that every strongly \(m\)-connected tournament
\(T\) admits a partition \(V_1,V_2\) of \(V(T)\) for which
each of \(T[V_1]\), \(T[V_2]\) and \(T[V_1,V_2]\) is
strongly \(k\)-connected. Kim, K\"uhn and Osthus~\cite{KKO}
proved that \(h(k)=O(k^6\log(2k))\).

One may further ask whether the orders of the two parts
can be prescribed. For integers \(k\ge 1\) and \(t\ge 2\),
let \(h_t(k)\) be the least positive integer \(m\) such that
every strongly \(m\)-connected tournament \(T\) of order \(n\)
admits such a partition with \(|V_1|=n_1\) and \(|V_2|=n_2\)
for any two integers \(n_1,n_2\) satisfying
\(n_1+n_2=n\) and \(n_1,n_2\ge n/t\).
If no such \(m\) exists, put \(h_t(k)\coloneqq\infty\).
The result of Qi, Yan and Zhou~\cite{QYZ} on bipartitions
with prescribed orders gives
\(h_{20}(k)=O(k^3\log(2k))\).
In particular, by taking the two parts to be as equal
in order as possible, we obtain
\(h(k)=O(k^3\log(2k))\).

On the other hand, the standard cyclic construction
on \(4k+1\) vertices gives \(h(k)\ge 2k+1\).  A linear upper bound would therefore determine the
order of magnitude of \(h(k)\). Gir\~ao and Letzter
raised the following question.  

\begin{question}[{\cite[Question~5.3]{GL}}]
\label{ques:linear-bound}
Is \(h(k)=O(k)\)?
\end{question}

In this paper, we answer Question~\ref{ques:linear-bound}
affirmatively and improve the lower bound on \(h(k)\)
to \(3k\). We also determine the order of magnitude of
\(h_t(k)\) uniformly in both parameters. 

\begin{theorem}\label{thm:main}
There exists an absolute constant \(C>0\) such that,
for all integers \(k\ge 1\) and \(t\ge 2\),
\[
3k\le h(k)\le Ck
\qquad\text{and}\qquad
h_t(k)=\Theta\bigl(t(k+\log t)\bigr),
\]
where the implicit constants are absolute.
\end{theorem}

Our proof uses the almost dominating sets of Kim,
K\"uhn and Osthus~\cite{KKO}. The paths joining these
sets may be arbitrarily long. By minimizing the total
length of a suitable family of paths, we can bound the
total number of internal vertices and adapt the path
exchange argument of Gir\~ao and Letzter~\cite{GL} to
control their neighborhoods. We then combine random
sampling with a deletion argument based on vertex
degrees to retain sufficiently many paths, independently
of the order of the tournament.

The rest of the paper is organized as follows.
Section~\ref{sec:prelim} contains the terminology and
auxiliary results and establishes the lower bounds.
Section~\ref{sec:proof} begins with an outline of the
proof of the upper bounds and gives the proof in four
subsections. Section~\ref{sec:remarks} contains some
concluding remarks.

\section{Preliminaries and lower bounds}\label{sec:prelim}

\subsection{Notation and terminology}

For a positive integer \(r\), let \([r]\coloneqq\{1,\ldots,r\}\).
All digraphs considered in this paper are finite and have
no loops or parallel arcs. For a digraph \(G\), we write
\(u\to v\) if \(uv\) is an arc of \(G\).
For \(S\subseteq V(G)\), we write
\(G-S\coloneqq G[V(G)\setminus S]\).
For \(v\in V(G)\), let
\[
N_G^+(v)\coloneqq \{u\in V(G):v\to u\},\qquad
N_G^-(v)\coloneqq \{u\in V(G):u\to v\}
\]
denote the \emph{out-neighborhood} and
\emph{in-neighborhood} of \(v\), respectively.
For \(\sigma\in\{+,-\}\), let
\(d_G^\sigma(v)\coloneqq |N_G^\sigma(v)|\).
Thus \(d_G^+(v)\) and \(d_G^-(v)\) are the
\emph{out-degree} and \emph{in-degree} of \(v\),
respectively.
We omit the subscript when \(G=T\).

A \emph{walk} in a digraph is a sequence of vertices
\(v_0,v_1,\ldots,v_\ell\) such that \(v_{i-1}\to v_i\)
for each \(1\le i\le\ell\). A walk is \emph{closed}
if \(v_0=v_\ell\). A \emph{path} is a walk in which
all vertices are distinct. For a path
\(P=v_0v_1\cdots v_\ell\), we call \(\ell\) its
\emph{length} and \(\ell+1\) its \emph{order}.
The vertices \(v_0\) and \(v_\ell\) are the
\emph{endpoints} of \(P\), and the remaining vertices
are its \emph{internal vertices}.
The \emph{interior} of \(P\) is the set
\(\Int(P)\coloneqq V(P)\setminus\{v_0,v_\ell\}\).
We say that a family of paths is \emph{internally disjoint}
if their interiors are pairwise disjoint.
In particular, distinct paths may have common endpoints. In a red--blue coloring of the vertices of a digraph,
a walk is \emph{monochromatic} if all its vertices
have the same color and \emph{alternating} if
consecutive vertices have different colors.

For a positive integer \(\ell\), a digraph \(G\) is
\emph{\(\ell\)-linked} if \(|V(G)|\ge 2\ell\) and,
for any \(2\ell\) distinct vertices
\(x_1,\ldots,x_\ell,y_1,\ldots,y_\ell\) of \(G\),
there exist pairwise vertex-disjoint paths
\(P_1,\ldots,P_\ell\) such that \(P_i\) is a path
from \(x_i\) to \(y_i\) for each \(i\in[\ell]\).

A tournament is \emph{transitive} if its vertices admit
an ordering in which every arc goes from an earlier
vertex to a later one. A vertex of a tournament is a
\emph{source} if it sends an arc to every other vertex,
and a \emph{sink} if it receives an arc from every
other vertex.

We use \(\Prob\) and \(\E\) to denote probability
and expectation, respectively. All logarithms are
natural unless otherwise stated.

\subsection{Some results on tournaments}

We shall use small almost dominating sets inducing
transitive subtournaments to construct paths
of length two.
Suppose that \(R[A]\) is transitive
with source \(a\).
If a vertex \(v\) outside \(A\)
has an in-neighbor \(u\) in \(A\setminus\{a\}\),
then \(a\to u\to v\). Similarly, if \(R[B]\) is
transitive with sink \(b\) and a vertex \(v\) outside
\(B\) has an out-neighbor \(w\) in \(B\setminus\{b\}\),
then \(v\to w\to b\).
The following lemma bounds the number of exceptional
vertices in each case.

\begin{lemma}\label{lem:almost-domination}
Let \(R\) be a tournament and let \(c\ge 2\) be an integer.
\begin{enumerate}[label=(\roman*)]
\item For every vertex \(x\in V(R)\) of positive in-degree,
there exist \(A\subseteq V(R)\) and \(a\in A\) such that
\(2\le |A|\le c\), \(R[A]\) is transitive with source
\(a\) and sink \(x\), and
\[
\bigl|\{v\in V(R)\setminus A:
N_R^-(v)\cap(A\setminus\{a\})=\varnothing\}\bigr|
\le 2^{-(c-2)}\bigl(d_R^-(x)-1\bigr).
\]

\item For every vertex \(y\in V(R)\) of positive out-degree,
there exist \(B\subseteq V(R)\) and \(b\in B\) such that
\(2\le |B|\le c\), \(R[B]\) is transitive with source
\(y\) and sink \(b\), and
\[
\bigl|\{v\in V(R)\setminus B:
N_R^+(v)\cap(B\setminus\{b\})=\varnothing\}\bigr|
\le 2^{-(c-2)}\bigl(d_R^+(y)-1\bigr).
\]
\end{enumerate}
\end{lemma}

\begin{proof}
It suffices to prove (i), since (ii) follows by reversing
all arcs.

We start with the sequence consisting of \(x\) and put
\(W\coloneqq N_R^-(x)\). Throughout the construction, \(W\) denotes
the common in-neighborhood of the vertices in the current
sequence.
We keep \(W\) nonempty so that we can choose
the source \(a\) from it at the end.

Suppose that \(|W|=w\ge 2\).
Since at most one vertex
of \(R[W]\) has in-degree zero and the sum of the
in-degrees is \(\binom{w}{2}\), there exists a vertex
\(u\in W\) such that
\[
1\le d^-_{R[W]}(u)
\le \frac{\binom{w}{2}}{w-1}
=\frac{w}{2}.
\]
As \(u\) sends an arc to every vertex in the sequence,
placing it at the beginning preserves transitivity.
The new common in-neighborhood
\(W'\coloneqq N^-_{R[W]}(u)\) is nonempty and satisfies
\[
|W'|-1\le \frac{w}{2}-1
\le \frac{|W|-1}{2}.
\]
Replacing \(W\) by \(W'\) at each step, we perform
this procedure \(c-2\) times, stopping earlier if
\(|W|=1\). Finally, choose any vertex \(a\in W\) and place it
at the beginning of the current sequence.
Let \(A\)
be the vertex set of the resulting sequence.
Since \(a\) is a common in-neighbor of all previously
chosen vertices, \(R[A]\) is transitive with source
\(a\) and sink \(x\). Moreover, \(2\le |A|\le c\).

By construction, \(W\) is the common in-neighborhood
of the vertices in \(A\setminus\{a\}\).
Since \(R\)
is a tournament, the vertices outside \(A\) having
no in-neighbor in \(A\setminus\{a\}\) are precisely
those in \(W\setminus\{a\}\).
If \(|W|=1\), there are no such vertices. Otherwise,
iterating the above inequality \(c-2\) times gives
\[
|W\setminus\{a\}|=|W|-1
\le 2^{-(c-2)}\bigl(d_R^-(x)-1\bigr),
\]
as required.
\end{proof}

To join sinks to sources by internally disjoint paths,
we use the following consequence of a theorem of
Meng, Rolek, Wang and Yu~\cite{MRWY}.

\begin{theorem}\label{thm:linked}
Let \(\ell\) be a positive integer. Every strongly
\(40\ell\)-connected tournament is \(\ell\)-linked.
\end{theorem}

We also need the following simple degree bound.
For any tournament \(R\), any \(\sigma\in\{+,-\}\)
and any real \(d\ge 0\),
\begin{equation}\label{eq:degreecount}
\bigl|\{v\in V(R):d_R^\sigma(v)\le d\}\bigr|\le 2d+1.
\end{equation}
Otherwise, the set \(S\) on the left has more than
\(2d+1\) vertices.
Then the average degree in direction
\(\sigma\) in \(R[S]\) is \((|S|-1)/2>d\),
contradicting the definition of \(S\).

\subsection{Probabilistic tools}

We shall use Markov's inequality and the following
standard Chernoff bound.
Let \(L\) be a sum of
independent Bernoulli random variables and let
\(\mu\coloneqq \E L\). Then, for any \(0<\delta<1\),
\[
\Prob\bigl(L\le (1-\delta)\mu\bigr)
\le \exp\left(-\frac{\delta^2\mu}{2}\right).
\]

We shall use the following lemma in
Subsection~\ref{sec:selection} to bound the expected
number of sampled paths we need to discard.

\begin{lemma}\label{lem:deletion}
Let \(0<a\le 1\), \(0<\eta<1\), and
\(0<p\le e^{-2/\eta}\).
Suppose that
\(w_1,\ldots,w_n\in[0,a]\) satisfy
\(\sum_{i=1}^n w_i\le 1\).

Form a random subset \(S\) of \([n]\) by including
each index independently with probability \(p\).
At each step, if \(\sum_{j\in S}w_j>\eta\),
choose an index \(i\in S\) of maximum weight
and replace \(S\) by \(S\setminus\{i\}\).
Otherwise, stop.
Let \(D_*\) denote the number
of indices removed. Then
\[
\E D_*\le
\bigl(\lceil 1/a\rceil+2\bigr)p^{\eta/(2a)}.
\]
\end{lemma}

\begin{proof}
Fix an integer \(t\ge 1\).
Let \(X_i\) be the
indicator that \(i\) is initially sampled, and put
\(b_t\coloneqq \min\{a,1/t\}\) and
\(W_t\coloneqq \sum_{i:w_i\le b_t}w_iX_i\).

To bound \(\Prob(D_*\ge t)\), we first show that
\(D_*\ge t\) implies \(W_t>\eta\).
Suppose that \(D_*\ge t\). Just before the
\(t\)th deletion, the remaining total weight exceeds
\(\eta\).
For each remaining index \(i\), the
\(t-1\) previously deleted indices all have weight
at least \(w_i\). Hence
\(tw_i\le \sum_{j=1}^n w_j\le 1\),
so \(w_i\le b_t\).
Thus all remaining weights
contribute to \(W_t\), giving \(W_t>\eta\).

For any \(\theta>0\), Markov's inequality gives
\[
\Prob(D_*\ge t)
\le \Prob(W_t>\eta)
\le e^{-\theta\eta}\E e^{\theta W_t}.
\]
Put \(\theta\coloneqq \log(1/p)/b_t\), so that
\(pe^{\theta b_t}=1\).
By convexity,
\(p(e^{\theta w}-1)\le (1-p)w/b_t\le w/b_t\)
for \(0\le w\le b_t\).
Using independence and \(\log(1+x)\le x\), we obtain
\begin{align*}
\log\E e^{\theta W_t}
&=\sum_{i:w_i\le b_t}
  \log\bigl(1+p(e^{\theta w_i}-1)\bigr)\\
&\le p\sum_{i:w_i\le b_t}(e^{\theta w_i}-1)\\
&\le \frac{1}{b_t}\sum_{i:w_i\le b_t}w_i
\le \frac{1}{b_t}.
\end{align*}
Since \(p\le e^{-2/\eta}\), we have
\(\theta\eta b_t=\eta\log(1/p)\ge 2\).
It follows that
\[
\Prob(D_*\ge t)
\le e^{-\theta\eta+1/b_t}
\le e^{-\theta\eta/2}
=p^{\eta/(2b_t)}
=p^{(\eta/2)\max\{1/a,t\}}.
\]

Let \(t_0\coloneqq \lceil 1/a\rceil\) and
\(\lambda\coloneqq p^{\eta/2}\le e^{-1}<1/2\).
By the tail-sum identity,
\begin{align*}
\E D_*
&=\sum_{t\ge 1}\Prob(D_*\ge t)
\le t_0\lambda^{1/a}
   +\sum_{t>t_0}\lambda^t\\
&=t_0\lambda^{1/a}
  +\frac{\lambda^{t_0+1}}{1-\lambda}\\
&\le (t_0+2)\lambda^{1/a}
=\bigl(\lceil 1/a\rceil+2\bigr)p^{\eta/(2a)},
\end{align*}
where the last inequality follows from
\(t_0+1\ge 1/a\) and \(1/(1-\lambda)\le 2\).
\end{proof}

\subsection{Lower bounds}\label{sec:lower}

We first show that \(h(k)\ge 3k\). The following construction
is a modification of that in~\cite[proof of Proposition~5.1]{KLOP}.

For a positive integer \(s\), arrange \(2s+1\) vertices on a
circle and let each vertex send an arc to the next \(s\)
vertices in clockwise order. Denote the resulting tournament
by \(R(s)\). After deleting at most \(s-1\) vertices, the
clockwise distance between any two consecutive remaining
vertices is at most \(s\). Thus the remaining vertices form
a Hamilton cycle in clockwise order and hence \(R(s)\) is
strongly \(s\)-connected.

\begin{figure}[H]
\centering
\begin{tikzpicture}[
  x=1cm, y=1cm, font=\small,
  matcharc/.style={
    -{Stealth[length=5.2pt,width=4.2pt]}, line width=.75pt,
    shorten <=2pt, shorten >=2.5pt
  },
  otherarcs/.style={
    -{Stealth[length=5.5pt,width=4.5pt]}, line width=.7pt,
    black!70, dashed, shorten <=1.5pt, shorten >=1.5pt
  }
]
  \def\rr{1.32}
  \def\sepAB{7.2}
  \foreach \xx/\name in {0/A,7.2/B}{
    \filldraw[fill=black!5, draw=black!32, line width=.45pt]
      (\xx,0) circle[radius=\rr cm];
    \node[font=\normalsize] at (\xx,0) {\(\name\)};
  }

  \foreach \j in {0,...,10}{
    \pgfmathsetmacro{\angleAB}{360*(\j-2)/11}
    \coordinate (left-\j) at (\angleAB:\rr);
    \coordinate (right-\j) at
      ({\sepAB-\rr*cos(\angleAB)},{\rr*sin(\angleAB)});
  }
  \foreach \j in {0,...,4}{
    \draw[matcharc] (left-\j) -- (right-\j);
    \fill (left-\j) circle (1.9pt);
    \fill (right-\j) circle (1.9pt);
  }
  \foreach \j in {5,...,10}{
    \draw[fill=white,line width=.6pt] (left-\j) circle (1.85pt);
    \draw[fill=white,line width=.6pt] (right-\j) circle (1.85pt);
  }
  \node[left=2pt] at (left-7) {\(x\)};
  \node[right=2pt] at (right-7) {\(y\)};
  \draw[otherarcs] (7.2,-1.32)
    .. controls (6.2,-2.47) and (1,-2.47) .. (0,-1.32)
    node[midway,above=3pt,text=black,font=\footnotesize]
      {All other arcs};
\end{tikzpicture}
\ifdefined\NextLinkTarget\NextLinkTarget{figure.lower-bound}\fi
\caption{The construction for \(k=2\). The five arcs from
\(A\) to \(B\) form a matching. The dashed arrow represents
all the arcs from \(B\) to \(A\).}
\label{fig:lower-bound}
\end{figure}
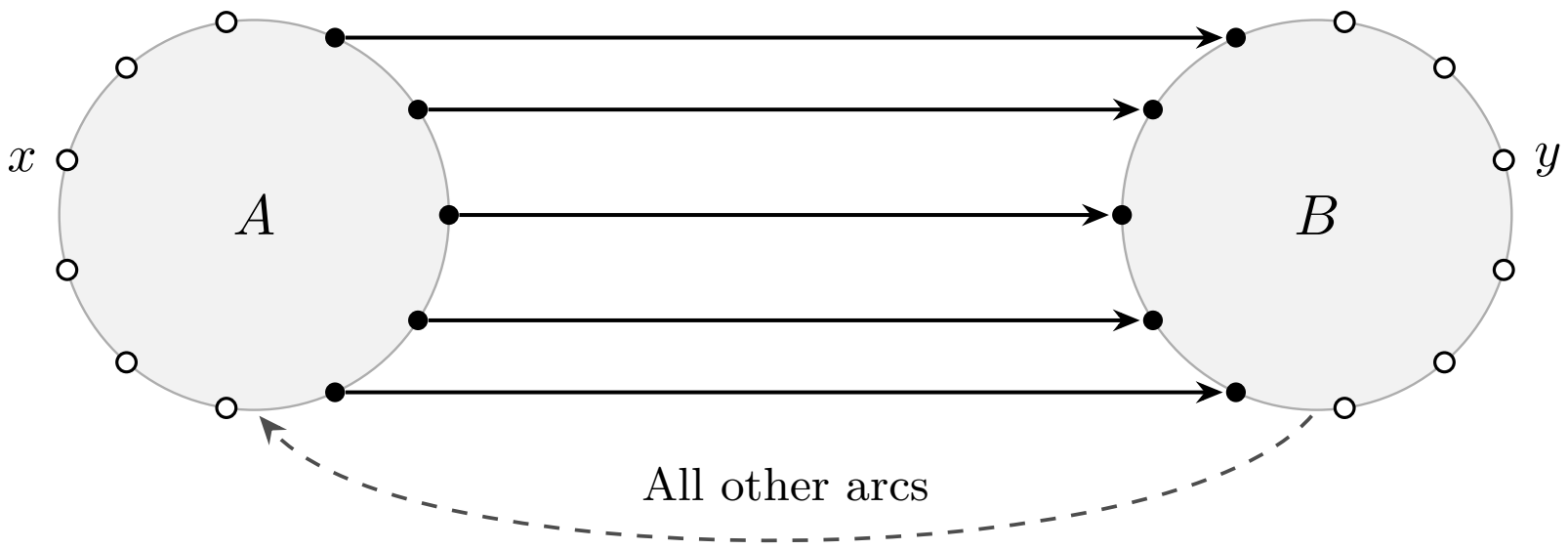

Put \(s\coloneqq 3k-1\) and take two disjoint copies of
\(R(s)\) with vertex sets \(A\) and \(B\), respectively.
Choose a matching of size \(s\) between \(A\) and \(B\)
and direct its edges from \(A\) to \(B\). Direct all the
remaining edges between \(A\) and \(B\) from \(B\) to \(A\)
(see Figure~\ref{fig:lower-bound}). Let \(T\) be the
resulting tournament.

Let \(S\subseteq V(T)\) with \(|S|<s\). Since the matching
has size \(s\), at least one of its arcs remains in \(T-S\).
Moreover, each of \(A\) and \(B\) contains \(s+1\) unmatched
vertices, so there is also an arc from \(B\setminus S\) to
\(A\setminus S\). Since both \(T[A\setminus S]\) and
\(T[B\setminus S]\) are strongly connected, so is \(T-S\).
Hence \(T\) is strongly \(s\)-connected.

Suppose to the contrary that there exists a partition
\(V_1,V_2\) of \(V(T)\) such that each of \(T[V_1]\),
\(T[V_2]\) and \(T[V_1,V_2]\) is strongly \(k\)-connected.
Then every vertex has at least \(k\) out-neighbors and
at least \(k\) in-neighbors in each of \(V_1\) and \(V_2\).
Let \(x\in A\) and \(y\in B\) be unmatched vertices.
Since \(N^+(x)\subseteq A\) and \(N^-(y)\subseteq B\), we have
\[
|A\cap V_i|\ge k\quad\text{and}\quad |B\cap V_i|\ge k
\qquad\text{for }i\in\{1,2\}.
\]
Thus each of the three subdigraphs contains at least \(k\)
arcs from \(A\) to \(B\). Otherwise, deleting the initial
vertices of all such arcs in one of these subdigraphs
would leave at least one vertex in each of \(A\) and \(B\)
but no path from \(A\) to \(B\). Since the three subdigraphs
are pairwise arc-disjoint, \(T\) has at least \(3k\) arcs
from \(A\) to \(B\), a contradiction. This proves that \(h(k)\ge 3k\). Since \(|V(T)|\) is even,
taking \(n_1=n_2=|V(T)|/2\) also gives \(h_t(k)\ge 3k\)
for every \(t\ge 2\).

We next show that \(h_t(k)\ge kt\). Deleting one vertex
from \(R(kt)\) gives a strongly \((kt-1)\)-connected
tournament of order \(n=2kt\). Take \(n_1=2k\) and
\(n_2=2k(t-1)\). Then \(n_1,n_2\ge n/t\). However, every
strongly \(k\)-connected tournament has at least \(2k+1\)
vertices, since each vertex has in-degree and out-degree
at least \(k\). Thus no such partition exists, and then it remains to show that \(h_t(k)=\Omega(t\log t)\) for
sufficiently large \(t\). 

Since \(h_t(k)\ge h_t(1)\),
it suffices to consider \(k=1\).
Put \(\ell\coloneqq\lfloor(\log_2 t)/2\rfloor\) and
\(n\coloneqq t\ell\). Suppose that a tournament \(T\) of order
\(n\) admits a partition \(V_1,V_2\) with \(|V_1|=\ell\)
such that \(T[V_1,V_2]\) is strongly connected. Then every
vertex of \(V_2\) has an in-neighbor in \(V_1\).

We now form a random tournament \(T\) of order \(n\) by
orienting each edge of the complete graph independently
in either direction with equal probability.
For a fixed set \(S\) of \(\ell\) vertices,
the probability that every vertex outside \(S\) has an
in-neighbor in \(S\) is \((1-2^{-\ell})^{n-\ell}\).
By the union bound, the probability that there exists
such a set is at most
\[
\binom n\ell(1-2^{-\ell})^{n-\ell}
\le \exp\bigl(\ell\log n-(n-\ell)2^{-\ell}\bigr)=o(1),
\]
since \(\ell\log n=O((\log t)^2)\) and
\((n-\ell)2^{-\ell}\ge (t-1)\ell/\sqrt t\).

For any two distinct vertices \(x,y\), the number of
paths of length two from \(x\) to \(y\) has distribution
\(\mathrm{Bin}(n-2,1/4)\). By the Chernoff bound and the
union bound, the probability that some ordered pair
has fewer than \((n-2)/8\) such paths is at most
\(n(n-1)e^{-(n-2)/32}=o(1)\).
Since the paths for each fixed pair have distinct internal
vertices and \((n-2)/8\ge n/10\) for \(n\ge 10\), it follows
that \(T\) is strongly \(\lfloor n/10\rfloor\)-connected
with probability \(1-o(1)\). Hence there exists a strongly \(\lfloor n/10\rfloor\)-connected
tournament of order \(n\) admitting no such partition
with \(n_1=\ell=n/t\) and \(n_2=n-\ell\).
This implies that \(h_t(1)>\lfloor n/10\rfloor\).
Since \(n=t\ell=\Theta(t\log t)\), we have
\(h_t(k)=\Omega(t\log t)\) for sufficiently large \(t\).
Together with \(h_t(k)\ge kt\), this gives
\(h_t(k)=\Omega\bigl(t(k+\log t)\bigr)\) for all \(k\ge 1\)
and \(t\ge 2\).

\section{Proof of the upper bounds}\label{sec:proof}

Since \(\lfloor n/2\rfloor\ge n/3\) for every \(n\ge 2\),
taking \(t=3\) gives \(h(k)\le h_3(k)\).
Thus it suffices to prove the upper bound on \(h_t(k)\).

We shall first show that \(h_t(k)=O(tk)\) for sufficiently
large \(k\) and \(2\le t\le e^k\), with an absolute implicit
constant. The general case will follow at the end of
this section.

\smallskip
\noindent\textbf{Outline of the proof.}
Let \(T\) be a tournament of order \(n\) whose connectivity
is at least a sufficiently large constant multiple of \(tk\).
Let \(n_1,n_2\) be integers with \(n_1+n_2=n\) and
\(n_1,n_2\ge n/t\).
Following~\cite{KKO,QYZ}, we seek a red--blue coloring
of \(V(T)\) with the following properties. After deleting
any set \(S\) of fewer than \(k\) vertices, we require an
alternating path from \(x\) to \(y\) for every ordered pair
of distinct remaining vertices \(x,y\). If \(x\) and \(y\)
have the same color, we also require a monochromatic path
from \(x\) to \(y\).

We shall color fewer than \(n/t\) vertices so that every
extension of this coloring satisfies both requirements.
Since \(n_1,n_2\ge n/t\), we may then color the remaining
vertices so as to obtain the prescribed orders.

We use small, pairwise disjoint sets \(B_j\) and \(A_i\),
where \(T[B_j]\) has sink \(b_j\) and \(T[A_i]\) has source
\(a_i\). Suppose that \(R\) is a path from \(b_j\) to \(a_i\)
whose internal vertices lie outside all these sets and
that \(S\) misses \(B_j\cup V(R)\cup A_i\). If \(x\) has
an out-neighbor \(b'\in B_j\setminus\{b_j\}\) and \(y\) has
an in-neighbor \(a'\in A_i\setminus\{a_i\}\), we obtain the walk
\[
 x\longrightarrow b'\longrightarrow b_j
 \xrightarrow{\ R\ }a_i\longrightarrow a'\longrightarrow y.
\]
This walk need not be a path, since \(R\) may contain
\(x\) or \(y\). To obtain a monochromatic walk, we color
all vertices of \(B_j\cup V(R)\cup A_i\) with the common
color of \(x\) and \(y\). For an alternating walk, the
two arcs at each end force \(b_j\) and \(a_i\) to have
the colors of \(x\) and \(y\), respectively. We color
the remaining vertices of each endpoint set with the
color opposite to that of its endpoint.
We thus prepare two monochromatic types of paths,
one for each color, and four alternating types,
one for each ordered pair of endpoint colors.

\begin{enumerate}[label=(\alph*),leftmargin=2em]

\item In Subsection~\ref{sec:candidates}, we construct
the sets \(B_j\) and \(A_i\) so that, outside small
exceptional sets, at most \(k-1\) indices \(j\) fail
to provide \(b'\) and at most \(k-1\) indices \(i\)
fail to provide \(a'\).
Thus \(3k\) paths of each type suffice if they are
vertex-disjoint even after including their endpoint
sets, since at most \(k-1\) further choices meet \(S\).
For exceptional vertices, we first find monochromatic
and alternating paths to or from suitable nonexceptional
vertices. This motivates the notion of \emph{safety}
in Definition~\ref{def:safety}.

\item In Subsection~\ref{sec:paths}, we construct \(O(k)\)
candidate paths with pairwise disjoint interiors.
We prescribe how many paths start at each \(b_j\)
and end at each \(a_i\), leave the pairing free and
minimize the total length.
By comparing this family with \(4t\) such families
whose paths have pairwise disjoint interiors, we show
that the candidate paths have at most \(n/(4t)\)
internal vertices altogether.

A path exchange argument shows that all but \(O(k)\)
out-neighbors of \(b_j\) are common out-neighbors of
the third and all subsequent internal vertices on
every path starting at \(b_j\).
A symmetric statement holds at each \(a_i\).
Thus checking safety for the internal vertices
requires only \(O(k)\) neighborhoods, regardless of
the lengths of the paths.

\item In Subsection~\ref{sec:selection}, we sample
candidate paths and discard some to obtain distinct
starts and distinct ends while leaving sufficiently
many neighbors available for coloring.
Consider a vertex \(v\) outside all candidate paths
and endpoint sets, and a candidate path \(P\).
If \(v\) has an out-neighbor in the middle block of
\(P\), minimality forces \(v\) to send arcs to every
vertex of its left block. Otherwise, \(P\) contains
only \(O(k)\) out-neighbors of \(v\).
By applying Lemma~\ref{lem:deletion} and grouping
vertices by out-degree, we bound the expected number
of deletions independently of the order of \(T\).
We treat in-neighbors similarly.
The resulting estimates allow us to retain \(126k\)
paths.

\item In Subsection~\ref{sec:bipartition}, we ensure
that each end block of every retained long path
contains at least \(k\) vertices of each color.
This supplies \(v\) with out-neighbors of both colors
whenever it sends an arc to the middle block of a
retained path. It also rules out using an entire
long path as a monochromatic route.

We partition the retained paths into batches of seven.
Each batch contains either at least three short paths
or at least five long paths, allowing us to construct
a route of the prescribed type while respecting the
block condition and the required parity.
This accounts for the \(6\cdot 3k\cdot 7=126k\)
retained paths.

We then randomly color at most \(n/(2t)\) additional
vertices so that every vertex is safe in both signs
under any extension of the coloring.
Fewer than \(n/t\) vertices have been colored altogether.
We complete the coloring to obtain the prescribed
orders and apply Lemma~\ref{lem:join}.

\end{enumerate}

\subsection{Construction of almost dominating sets}
\label{sec:candidates}

Fix \(0<\varepsilon<1/16\) and set
\(\rho\coloneqq 10^{-3}\) and \(\eta\coloneqq 1/16\).
Choose a positive integer \(B\) such that
\(\rho B/4>126\).
Choose a sufficiently large positive integer \(M\)
in terms of \(\varepsilon,\rho,B\) such that
\(\rho/M\le e^{-2/\eta}\), and then a sufficiently
large positive integer \(C_0\) in terms of
\(M,\varepsilon,\rho,B\).
Fix a sufficiently large integer \(k\) and an integer
\(t\) with \(2\le t\le e^k\). Throughout this section,
\(o(1)\) denotes a quantity tending to zero as
\(k\to\infty\), uniformly in \(t\) and the order of
the tournament.
Put
\[
r\coloneqq Bk,\qquad
c\coloneqq 2+\lceil\log_2(B/\varepsilon)\rceil,\qquad
m\coloneqq C_0Mk.
\]
We may assume that
\begin{equation}\label{eq:constant-requirements}
m-2rc\ge 40rM,\qquad
2rc+5rM\le \frac{m}{8},\qquad
C_0M\ge 56.
\end{equation}

Let \(T\) be a strongly \(4tm\)-connected tournament of
order \(n\).
Since every vertex has in-degree and
out-degree at least \(4tm\), we have
\(n\ge 8tm+1>2r\) by~\eqref{eq:constant-requirements}. Order the vertices of \(T\) by nondecreasing in-degree
and let
\[
X\coloneqq \{x_1,\ldots,x_r\}\qquad\text{and}\qquad
Y\coloneqq \{y_1,\ldots,y_r\}
\]
be the sets of the first and last \(r\) vertices,
respectively.
Then \(X\cap Y=\varnothing\).
Since \(d^+(v)+d^-(v)=n-1\) for every \(v\in V(T)\),
\(Y\) consists of \(r\) vertices of smallest out-degree.

We seek \(2r\) pairwise disjoint sets
\(A_1,\ldots,A_r,B_1,\ldots,B_r\), each of size
between \(2\) and \(c\), such that for every \(i\in[r]\),
\(T[A_i]\) is transitive with source \(a_i\) and sink
\(x_i\), and \(T[B_i]\) is transitive with source
\(y_i\) and sink \(b_i\). For any such family of sets, put
\[
D\coloneqq \bigcup_{i\in[r]}(A_i\cup B_i),\qquad
\delta^-\coloneqq \min_{v\notin X}d^-(v),\qquad
\delta^+\coloneqq \min_{v\notin Y}d^+(v).
\]
Let \(E^-\) be the set of vertices outside \(D\) that have no
in-neighbor in \(A_i\setminus\{a_i\}\) for at least \(k\) indices
\(i\). Similarly, let \(E^+\) be the set of vertices outside \(D\)
that have no out-neighbor in \(B_i\setminus\{b_i\}\) for at least
\(k\) indices \(i\).

Since we shall later exclude exceptional vertices from
individual neighborhoods, we need to bound the sizes of
\(E^+\) and \(E^-\) in terms of \(\delta^+\) and
\(\delta^-\), respectively.
The following lemma provides
such bounds.

\begin{lemma}\label{lem:sets}
The sets \(A_1,\ldots,A_r,B_1,\ldots,B_r\) can be
chosen as above so that
\[
|D|\le 2rc,\qquad
|E^-|\le\varepsilon\delta^-,
\qquad
|E^+|\le\varepsilon\delta^+.
\]
\end{lemma}

\begin{proof}
We construct \(A_1,\ldots,A_r,B_1,\ldots,B_r\) in this
order. To ensure that these sets are pairwise disjoint
and avoid the prescribed vertices of the other sets,
we construct \(A_i\) and \(B_i\) in the subtournaments
\(R_i\) and \(R_i'\), respectively, where
\[
\begin{aligned}
R_i
&\coloneqq T-\left(
((X\cup Y)\setminus\{x_i\})
\cup\bigcup_{j<i}A_j
\right),\\
R_i'
&\coloneqq T-\left(
((X\cup Y)\setminus\{y_i\})
\cup\bigcup_{j=1}^r A_j
\cup\bigcup_{j<i}B_j
\right).
\end{aligned}
\]

By construction, each previously chosen set contains
exactly one vertex of \(X\cup Y\). Hence \(x_i\in V(R_i)\) and \(y_i\in V(R_i')\).
Since each previously chosen set contains at most
\(c-1\) vertices outside \(X\cup Y\), at most
\((2r-1)+(2r-1)(c-1)=(2r-1)c<m\) vertices are
deleted at any step.
As every vertex of \(T\) has
in-degree and out-degree at least \(4tm\), we have
\(d^-_{R_i}(x_i)>0\) and \(d^+_{R_i'}(y_i)>0\).
Applying Lemma~\ref{lem:almost-domination}(i) to
\(x_i\) in \(R_i\), we obtain \(A_i\) with source
\(a_i\) and sink \(x_i\). Similarly, applying
Lemma~\ref{lem:almost-domination}(ii) to \(y_i\)
in \(R_i'\), we obtain \(B_i\) with source \(y_i\)
and sink \(b_i\).
The resulting sets are pairwise
disjoint, each of size at most \(c\), and hence
\(|D|\le 2rc\).

We next bound the sizes of the exceptional sets.
Since all vertices deleted in forming \(R_i\) and
\(R_i'\) belong to \(D\), we have
\(V(T)\setminus D\subseteq V(R_i)\cap V(R_i')\).
By Lemma~\ref{lem:almost-domination}, for each \(i\in[r]\),
\begin{align*}
\bigl|\{v\notin D:
N^-(v)\cap(A_i\setminus\{a_i\})=\varnothing\}\bigr|
&\le 2^{-(c-2)}\bigl(d^-_{R_i}(x_i)-1\bigr)
\le 2^{-(c-2)}\delta^-,\\
\bigl|\{v\notin D:
N^+(v)\cap(B_i\setminus\{b_i\})=\varnothing\}\bigr|
&\le 2^{-(c-2)}\bigl(d^+_{R_i'}(y_i)-1\bigr)
\le 2^{-(c-2)}\delta^+,
\end{align*}
where the last inequalities follow from
\(d^-_{R_i}(x_i)\le d^-(x_i)\le\delta^-\) and
\(d^+_{R_i'}(y_i)\le d^+(y_i)\le\delta^+\)
by the choice of \(X\) and \(Y\).

For each \(\sigma\in\{+,-\}\), we count the pairs
\((v,i)\) for which \(v\notin D\) has no corresponding
neighbor for index \(i\). Each vertex of \(E^\sigma\)
contributes at least \(k\) such pairs, whereas each
index contributes at most \(2^{-(c-2)}\delta^\sigma\)
pairs.
Since \(r=Bk\) and
\(2^{-(c-2)}\le\varepsilon/B\), we obtain
\[
k|E^\sigma|
\le r2^{-(c-2)}\delta^\sigma
\le k\varepsilon\delta^\sigma,
\]
as required.
\end{proof}

We next give a sufficient condition for a red--blue
coloring of \(V(T)\) to yield the desired partition.

A \emph{route} is a path from some \(b_j\) to some
\(a_i\) whose internal vertices lie outside \(D\).
We call \(B_j\) and \(A_i\) its \emph{endpoint sets}.
A route together with its two endpoint sets forms
a \emph{group}.
We distinguish six types of routes,
two monochromatic types corresponding to the two
colors and four alternating types corresponding to
the four ordered pairs of endpoint colors.
A group inherits the type of its route.

We impose the following \emph{endpoint color conditions}.
For a monochromatic route, all vertices in \(B_j\cup A_i\)
must have the same color as the route. For an alternating
route, every vertex in \(B_j\setminus\{b_j\}\) must have
the color opposite to that of \(b_j\), and similarly
for \(A_i\setminus\{a_i\}\) and \(a_i\).

To connect two vertices \(x\) and \(y\) using a route,
we may first need a path from \(x\) to a vertex outside
\(D\cup E^+\) and a path from a vertex outside
\(D\cup E^-\) to \(y\). This motivates the following
definition.

\begin{defn}\label{def:safety}
Consider a partial red--blue coloring of \(V(T)\)
and let \(v\) be a colored vertex. All paths in this
definition consist entirely of colored vertices.
A path of length zero is regarded as both monochromatic
and alternating.

\begin{enumerate}[label=(\roman*)]
\item We say that \(v\) is \emph{positive-safe} if,
for every \(S\subseteq V(T)\setminus\{v\}\) with
\(|S|<k\), there exist a monochromatic path and an
alternating path in \(T-S\) from \(v\) to vertices
outside \(D\cup E^+\).

\item We say that \(v\) is \emph{negative-safe} if,
for every \(S\subseteq V(T)\setminus\{v\}\) with
\(|S|<k\), there exist a monochromatic path and an
alternating path in \(T-S\) from vertices outside
\(D\cup E^-\) to \(v\).
\end{enumerate}

The two paths may end at different vertices in (i)
and start at different vertices in (ii).
We refer to (i) and (ii) as safety in signs \(+\)
and \(-\), respectively.
\end{defn}

\begin{observation}\label{obs:safety}
For each \(\sigma\in\{+,-\}\), the following hold.
\begin{enumerate}[label=(\roman*)]
\item Every colored vertex \(v\notin D\cup E^\sigma\)
is safe in sign \(\sigma\).

\item A colored vertex \(v\) is safe in sign \(\sigma\)
if \(N^\sigma(v)\) contains at least \(k\) vertices
of each color that are safe in sign \(\sigma\).
\end{enumerate}
\end{observation}

\begin{proof}
Part (i) follows immediately by considering the path
consisting of \(v\) alone.

For (ii), by symmetry, it suffices to consider
\(\sigma=+\).
Let \(S\subseteq V(T)\setminus\{v\}\)
with \(|S|<k\).
Since \(v\) has at least \(k\)
positive-safe out-neighbors of each color, we can
choose two such vertices \(u,w\notin S\) so that
\(u\) has the same color as \(v\) and \(w\) has
the opposite color.
By Definition~\ref{def:safety}, \(T-S\) contains
a monochromatic path \(P\) from \(u\) and an
alternating path \(Q\) from \(w\), both ending
outside \(D\cup E^+\).
Then \(vP\) and \(vQ\)
are monochromatic and alternating walks,
respectively. Deleting closed subwalks preserves
both properties and yields the required paths.
Thus \(v\) is positive-safe.
\end{proof}

We now combine the notion of safety with the six
types of routes.

\begin{lemma}\label{lem:join}
Let \(V_1\) and \(V_2\) be the color classes of a
red--blue coloring of \(V(T)\).
Suppose that the
following conditions hold.
\begin{enumerate}[label=(\roman*)]
\item Every vertex is safe in both signs.

\item There are \(18k\) pairwise vertex-disjoint groups
satisfying the endpoint color conditions, with \(3k\)
groups of each of the six types.
\end{enumerate}
Then each of \(T[V_1]\), \(T[V_2]\) and \(T[V_1,V_2]\)
is strongly \(k\)-connected.
\end{lemma}

\begin{proof}
By (ii), there are \(3k\) pairwise vertex-disjoint
monochromatic groups of each color. Hence
\(|V_1|,|V_2|\ge 3k\ge k+1\).

Let \(S\subseteq V(T)\) with \(|S|<k\), and let \(x,y\)
be any two distinct vertices of \(T-S\).
We shall show
that \(T-S\) contains an alternating path from \(x\)
to \(y\) and, if \(x\) and \(y\) have the same color,
a monochromatic path from \(x\) to \(y\).

By (i), \(x\) is positive-safe and \(y\) is negative-safe.
Thus, by Definition~\ref{def:safety}, there exist
a path \(P\) from \(x\) to some \(x'\notin D\cup E^+\)
and a path \(Q\) from some \(y'\notin D\cup E^-\)
to \(y\) in \(T-S\).
We choose both \(P\) and \(Q\)
to be alternating or monochromatic according to the
type of path we seek. In the monochromatic case, we consider the \(3k\)
monochromatic groups of the common color of \(x\)
and \(y\). In the alternating case, we consider the
\(3k\) alternating groups whose routes start and end
with the colors of \(x'\) and \(y'\), respectively.

Since these groups are pairwise vertex-disjoint,
at most \(|S|\) of them meet \(S\).
As \(x'\notin E^+\),
there are at most \(k-1\) indices \(j\) such that
\(N^+(x')\cap(B_j\setminus\{b_j\})=\varnothing\).
Similarly, there are at most \(k-1\) indices \(i\)
such that
\(N^-(y')\cap(A_i\setminus\{a_i\})=\varnothing\).
Since the groups have distinct endpoint sets and
\(3k-|S|-2(k-1)>0\), we can choose a group disjoint
from \(S\) with a route \(R\) from \(b_j\) to \(a_i\)
and vertices
\[
b'\in N^+(x')\cap(B_j\setminus\{b_j\})
\quad\text{and}\quad
a'\in N^-(y')\cap(A_i\setminus\{a_i\}).
\]
Since \(b_j\) is the sink of \(T[B_j]\) and \(a_i\)
is the source of \(T[A_i]\), we have \(b'\to b_j\)
and \(a_i\to a'\).
Thus we obtain a walk in \(T-S\) of the form
\[
x\xrightarrow{\ P\ }x'
\to b'\to b_j
\xrightarrow{\ R\ }a_i
\to a'\to y'
\xrightarrow{\ Q\ }y.
\]
By the endpoint color conditions, this walk is
alternating or monochromatic, as required.
Deleting closed subwalks yields a path of the same
type from \(x\) to \(y\) in \(T-S\).
Then the alternating paths give strong \(k\)-connectivity
of \(T[V_1,V_2]\), while the monochromatic paths give
strong \(k\)-connectivity of \(T[V_1]\) and \(T[V_2]\).
\end{proof}

\subsection{Construction of a family of paths}
\label{sec:paths}

We now construct paths from the \(b_j\)'s to the
\(a_i\)'s.
By Lemma~\ref{lem:join}, there is no need
to prescribe the pairing of their endpoints.
We shall exploit this freedom to minimize the total
length of the paths.

A family of paths from the \(b_j\)'s to the \(a_i\)'s
is \emph{feasible} if the paths have nonempty, pairwise
disjoint interiors outside \(D\), exactly \(M\) paths
start at each \(b_j\), and exactly \(M\) paths end
at each \(a_i\). Put \(N\coloneqq rM\).

To bound the total number of internal vertices, we first
construct \(4t\) feasible families such that the interiors
of all \(4tN\) paths are pairwise disjoint.
Since \(T\) is strongly \(4tm\)-connected, \(T-D\) is
strongly \((4tm-|D|)\)-connected. By Lemma~\ref{lem:sets}
and~\eqref{eq:constant-requirements}, we have
\[
4tm-|D|\ge 4t(m-2rc)\ge 40(4tN).
\]
It follows from Theorem~\ref{thm:linked} that \(T-D\)
is \(4tN\)-linked.

For each \(j\in[r]\), choose \(4tM\) out-neighbors of
\(b_j\) outside \(D\), and for each \(i\in[r]\), choose
\(4tM\) in-neighbors of \(a_i\) outside \(D\), so that
all \(8tN\) chosen vertices are distinct. This can be
done greedily since each of these neighborhoods contains
at least \(4tm-|D|\ge 40(4tN)\) vertices outside \(D\).

Partition each of the \(2r\) sets of chosen vertices into
\(4t\) sets of size \(M\), indexed by \([4t]\).
For each \(\ell\in[4t]\), pair the \(N\) out-neighbors
of index \(\ell\) with the \(N\) in-neighbors of the same
index arbitrarily. Since \(T-D\) is \(4tN\)-linked, we can
join all \(4tN\) pairs by pairwise vertex-disjoint paths
in \(T-D\), each from the chosen out-neighbor to the
corresponding in-neighbor.
If the initial and terminal vertices \(u\) and \(v\) of
such a path \(P\) were chosen for \(b_j\) and \(a_i\),
respectively, we extend \(P\) to \(b_jPa_i\) by
adding the arcs \(b_j\to u\) and \(v\to a_i\).
The \(N\) paths of each index \(\ell\) form a feasible
family \(\mathcal Q_\ell\).

Among all feasible families, choose a family
\(\mathcal P\) such that
\begin{equation}\label{eq:minimality}
\sum_{P\in\mathcal P}|\Int(P)|
\le \sum_{Q\in\mathcal Q}|\Int(Q)|
\quad\text{for every feasible family }\mathcal Q.
\end{equation}
Since the interiors of all \(4tN\) paths are pairwise
disjoint and lie outside \(D\), we have
\begin{equation}\label{eq:total-interiors}
\sum_{P\in\mathcal P}|\Int(P)|
\le \frac{1}{4t}\sum_{\ell=1}^{4t}
    \sum_{Q\in\mathcal Q_\ell}|\Int(Q)|
\le \frac{n-|D|}{4t}.
\end{equation}

We call the members of \(\mathcal P\)
\emph{candidate paths}. A vertex outside \(D\) is
\emph{external} if it lies on no candidate path.

Since the pairing of the endpoints is not prescribed,
we may exchange the terminal segments of two candidate
paths while preserving the number of paths starting
and ending at each vertex. We use this observation
to establish the following lemma.

\begin{lemma}\label{lem:support}
Let \(\mathcal P\) be a feasible family satisfying
\eqref{eq:minimality}.
\begin{enumerate}[label=(\roman*)]
\item For each \(j\in[r]\), there exists a set
\(J_{b_j}\subseteq N^+(b_j)\setminus D\) of size
at most \(N\) such that every candidate path
\(P=b_j u_1\cdots u_s a\) satisfies
\[
N^+(b_j)\setminus(D\cup J_{b_j})
\subseteq N^+(u_h)
\qquad (3\le h\le s).
\]

\item For each \(i\in[r]\), there exists a set
\(J_{a_i}\subseteq N^-(a_i)\setminus D\) of size
at most \(N\) such that every candidate path
\(P=bu_1\cdots u_s a_i\) satisfies
\[
N^-(a_i)\setminus(D\cup J_{a_i})
\subseteq N^-(u_h)
\qquad (1\le h\le s-2).
\]
\end{enumerate}
\end{lemma}

\begin{proof}
We prove (i) by adapting the path exchange argument
in~\cite[Claim~4.2]{GL}. Fix \(b\coloneqq b_j\).
For each \(Q\in\mathcal P\) with
\(N^+(b)\cap\Int(Q)\ne\varnothing\), choose the last
out-neighbor of \(b\) in \(\Int(Q)\) along \(Q\).
Let \(J_b\) be the set of all vertices chosen in this
way.
Then \(|J_b|\le N\).

Suppose to the contrary that there exist a candidate
path \(P=bu_1\cdots u_s a\), an integer \(h\) with
\(3\le h\le s\), and a vertex
\(z\in N^+(b)\setminus(D\cup J_b)\) such that
\(z\notin N^+(u_h)\). By~\eqref{eq:minimality}, \(u_1\) is the only
out-neighbor of \(b\) in \(\Int(P)\).
As \(u_1\in J_b\), we have
\(z\notin\Int(P)\). In particular, \(z\ne u_h\),
so \(z\to u_h\).
If \(z\) is external, replacing \(P\) by
\(bzu_h\cdots u_s a\) yields a feasible family
with \(h-2>0\) fewer internal vertices,
contradicting~\eqref{eq:minimality}.
Thus \(z=w_p\) for some candidate path
\(Q=b'w_1\cdots w_q a'\ne P\).

Since \(w_p\in N^+(b)\setminus J_b\), there exists
an index \(p'\) with \(p<p'\le q\) such that
\(b\to w_{p'}\). Using the arcs \(b\to w_{p'}\) and
\(w_p\to u_h\), we replace \(P\) and \(Q\) by
\(bw_{p'}\cdots w_q a'\)
and
\(b'w_1\cdots w_pu_h\cdots u_s a\),
respectively.
The two new paths have the same
starting vertices as \(P\) and \(Q\), respectively,
with their terminal vertices interchanged.
Their interiors are nonempty, pairwise disjoint
and contained in
\[
(\Int(P)\cup\Int(Q))
\setminus\{u_1,\ldots,u_{h-1}\}.
\]
Thus we obtain a feasible family with fewer internal
vertices, contradicting~\eqref{eq:minimality}.
This proves (i).

Part (ii) follows from (i) by reversing all arcs
of \(T\) and all paths in \(\mathcal P\), since this
preserves the minimality condition.
\end{proof}

We next consider the neighbors of an external vertex
along a candidate path.

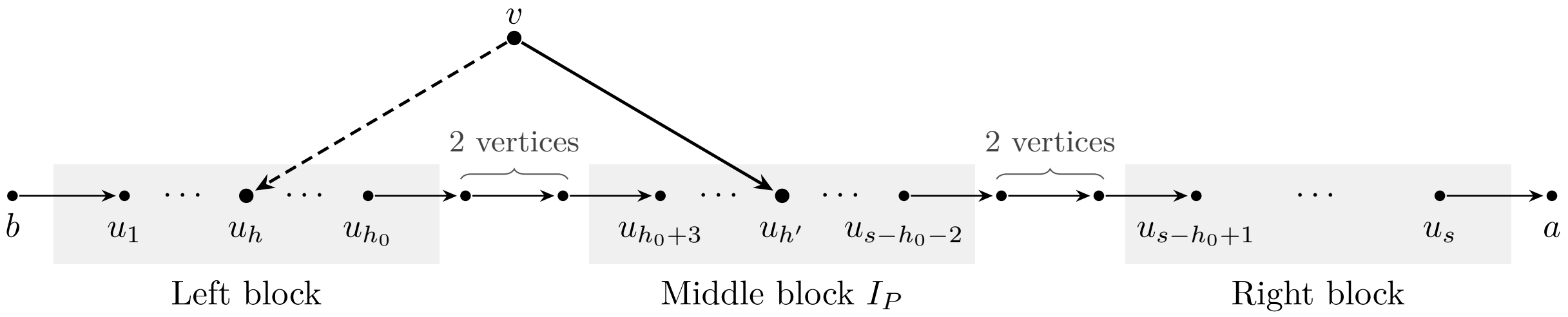
\begin{figure}[htbp]
\centering
\begin{tikzpicture}[
  font=\small,
  inner sep=1pt,
  parc/.style={
    line width=.5pt,
    shorten <=2pt,
    shorten >=2.5pt,
    -{Stealth[length=4.2pt,width=3.5pt]}
  },
  varc/.style={
    line width=.9pt,
    shorten <=2.5pt,
    shorten >=3pt,
    -{Stealth[length=5.5pt,width=4.6pt]}
  },
  gap/.style={
    black!65,
    thin,
    decorate,
    decoration={brace,amplitude=3pt}
  }
]

  \foreach \x/\partname in {
    2.4/Left block,
    7.9/Middle block $I_P$,
    13.4/Right block
  }{
    \fill[black!6]
      (\x-1.98,-.70) rectangle (\x+1.98,.32);
    \node at (\x,-1.03) {\strut\partname};
  }

  \foreach \p/\x in {
    b/0,
    l/1.15,
    t/2.4,
    h/3.65,
    g1/4.65,
    g2/5.65,
    m/6.65,
    n/7.9,
    o/9.15,
    g3/10.15,
    g4/11.15,
    r/12.15,
    s/14.65,
    a/15.8
  }{
    \coordinate (\p) at (\x,0);
    \fill (\p) circle (1.55pt);
  }

  \foreach \p/\q in {b/l,h/g1,g1/g2,g2/m,o/g3,g3/g4,g4/r,s/a}{
    \draw[parc] (\p) -- (\q);
  }

  \foreach \x in {1.775,3.025,7.275,8.525,13.4}
    \node at (\x,0) {$\cdots$};

  \foreach \p/\txt in {
    b/b,
    l/u_1,
    t/u_h,
    h/u_{h_0},
    m/u_{h_0+3},
    n/u_{h'},
    o/u_{s-h_0-2},
    r/u_{s-h_0+1},
    s/u_s,
    a/a
  }
    \node[anchor=base]
      at ([yshift=-12pt]\p) {$\txt$};

  \foreach \x in {5.15,10.65}{
    \draw[gap]
      (\x-.55,.17) -- (\x+.55,.17);
    \node[font=\footnotesize,black!75]
      at (\x,.56) {2 vertices};
  }

  \coordinate (v) at (5.15,1.62);

  \draw[varc] (v) -- (n);

  \draw[varc,dash pattern=on 3.5pt off 2pt]
    (v) -- (t);

  \foreach \p in {v,t,n}
    \fill (\p) circle (2.1pt);

  \node[above=3pt] at (v) {$v$};

\end{tikzpicture}

\ifdefined\NextLinkTarget
  \NextLinkTarget{figure.path-blocks}
\fi

\caption{For an external vertex \(v\), the solid arc
\(v\to u_{h'}\) forces the dashed arc \(v\to u_h\).
Otherwise, \(u_hvu_{h'}\) would replace a segment of
length at least three, contradicting~\eqref{eq:minimality}.}
\label{fig:path-blocks}
\end{figure}

Put \(h_0\coloneqq 3k+20\). A candidate path
\(P=bu_1\cdots u_s a\) is \emph{long} if its order
exceeds \(6k+50\) and \emph{short} otherwise.
For a long path \(P\), the first and last \(h_0\)
internal vertices form its \emph{left block} and
\emph{right block}, respectively.
We refer to these
two blocks as the \emph{end blocks} of \(P\).
We define the \emph{middle block} of \(P\) by
\[
I_P\coloneqq\{u_h:h_0+3\le h\le s-h_0-2\}.
\]
Exactly two vertices separate \(I_P\) from each end block
(see Figure~\ref{fig:path-blocks}).
For a short path \(P\), put \(I_P\coloneqq\varnothing\).
If \(P\) is long, then \(s\ge 2h_0+9\) and exactly
\(2h_0+4=6k+44\) internal vertices lie outside \(I_P\).
If \(P\) is short, then \(s\le 6k+48\). In either case,
\begin{equation}\label{eq:middleloss}
|\Int(P)\setminus I_P|\le 56k.
\end{equation}

The following lemma is an immediate consequence of
the definition of \(I_P\) and~\eqref{eq:minimality}.

\begin{lemma}\label{lem:block}
Let \(v\) be an external vertex and \(P\) a long
candidate path.
\begin{enumerate}[label=(\roman*)]
\item If \(v\) has an out-neighbor in \(I_P\), then
every vertex of the left block is an out-neighbor
of \(v\).

\item If \(v\) has an in-neighbor in \(I_P\), then
every vertex of the right block is an in-neighbor
of \(v\).
\end{enumerate}
\end{lemma}

\subsection{Selection of the paths}\label{sec:selection}

Our aim is to select \(126k\) candidate paths with distinct
starting vertices and distinct ending vertices.
We shall
color their internal vertices to construct the routes
required by Lemma~\ref{lem:join}. To ensure the safety
of the remaining vertices, we need to control the number
of their in- and out-neighbors lying in the interiors
of the selected paths.

Consider a candidate path \(P=bu_1\cdots u_s a\).
Lemma~\ref{lem:support} will give positive safety for
\(u_h\) when \(h\ge 3\) and negative safety when
\(h\le s-2\).
Thus we need only check positive safety
for the first two internal vertices and negative safety
for the last two.

For \(h\in[s]\), we call \(u_h\) a \emph{boundary vertex}
of \(P\) if \(h\le 2\) or \(h\ge s-1\).
The \emph{checked pairs} of \(P\) are the pairs
\((u_h,+)\) with \(h\le 2\) and the pairs \((u_h,-)\)
with \(h\ge s-1\).
For each checked pair \((u_h,\sigma)\), we shall consider
the neighborhood \(N^\sigma(u_h)\).
Let \(H\) be the set of all boundary vertices.
Since each candidate path has at most four boundary
vertices, we have \(|H|\le 4N\).
By~\eqref{eq:minimality}, no internal vertex of \(P\)
sends an arc to a later internal vertex other than its
immediate successor. Thus, for every checked pair
\((u_h,\sigma)\) of \(P\), we have
\begin{equation}\label{eq:boundary}
|N^\sigma(u_h)\cap\Int(P)|\le 1.
\end{equation}

We shall check these pairs directly on the selected
paths. To handle the boundary vertices of the other
paths, we first choose and color a set \(K\subseteq H\)
as in the following claim and then select paths avoiding
\(K\). Once every vertex of \(K\) is safe in both signs,
the remaining boundary vertices may be colored arbitrarily
by Observation~\ref{obs:safety}(ii).

\begin{claim}\label{lem:K}
There exists a set \(K\subseteq H\) of size at most
\(74r\sqrt M\) with a red--blue coloring such that
every vertex of \(H\setminus K\) has at least \(k\)
in-neighbors and at least \(k\) out-neighbors of
each color in \(K\).
\end{claim}

\begin{proof}
Let \(K_0\) consist of the vertices of \(H\) whose
in-degree or out-degree in \(T[H]\) is less than
\(16k\sqrt M\). By~\eqref{eq:degreecount}, there are
at most \(32k\sqrt M+1\) such vertices in each direction.
Thus \(|K_0|\le 64k\sqrt M+2\).

We first show that it suffices to find a set
\(S\subseteq H\) of size at most \(8r\sqrt M\) such that
every vertex of \(H\setminus K_0\) has at least \(8k\)
in-neighbors and at least \(8k\) out-neighbors in \(S\).
Suppose that such a set \(S\) exists and put
\(K\coloneqq K_0\cup S\). Then
\[
|K|\le 64k\sqrt M+2+8r\sqrt M\le 74r\sqrt M,
\]
and every vertex of \(H\setminus K\) has at least
\(8k\) in-neighbors and at least \(8k\) out-neighbors
in \(K\).

Color each vertex of \(K\) independently red or blue
with equal probability. Fix \(v\in H\setminus K\),
a sign \(\sigma\in\{+,-\}\) and a color.
The number of vertices of this color in
\(N^\sigma(v)\cap K\) has mean at least \(4k\).
By the Chernoff bound, the probability that this
number is less than \(k\) is at most \(e^{-k/2}\).
By the union bound, the desired coloring exists with
probability at least \(1-4|H|e^{-k/2}=1-o(1)\).
Therefore, it remains to find such a set \(S\).

We choose \(S\subseteq H\) at random by including each
vertex of \(H\) independently with probability
\(1/\sqrt M\). Since
\(|H|\le 4N=4rM\), we have
\(\E|S|\le 4r\sqrt M\).
By Markov's inequality,
\(\Prob(|S|>8r\sqrt M)\le 1/2\).
For each \(v\in H\setminus K_0\) and
\(\sigma\in\{+,-\}\), let \(L\coloneqq |N^\sigma(v)\cap S|\).
Then \(\mu\coloneqq \E L=d^\sigma_{T[H]}(v)/\sqrt M\ge 16k\).
By the Chernoff bound,
\[
\Prob(L<8k)\le \Prob(L\le\mu/2)
\le e^{-\mu/8}\le e^{-2k}.
\]
Since there are at most \(2|H|\le 8N\) choices of
\((v,\sigma)\), the union bound implies that \(S\)
satisfies all the required properties with probability
at least \(1/2-8Ne^{-2k}>0\) for sufficiently large \(k\).
This completes the proof.
\end{proof}

Fix a set \(K\) and a red--blue coloring of \(K\)
as in Claim~\ref{lem:K}. Put \(Z\coloneqq D\cup K\).

For each vertex of \(Z\), we need to bound the proportion
of its neighbors in each direction lying in the interiors
of the selected paths. For internal vertices of these
paths, Lemma~\ref{lem:support} allows us to restrict
our attention to the checked pairs.

Let \(v\) be an external vertex and let
\(\sigma\in\{+,-\}\).
If \(N^\sigma(v)\) meets the
middle block of some selected path, then it contains
an entire end block by Lemma~\ref{lem:block}.
We shall ensure that each end block contains at least
\(k\) vertices of each color.
Thus we need such a bound
only when \(N^\sigma(v)\) misses the middle blocks of
all selected paths.

\Needspace{14\baselineskip}
The following lemma shows that these neighborhood bounds
can be achieved simultaneously.

\begin{lemma}\label{lem:select}
There exist \(126k\) candidate paths avoiding \(K\) with
distinct starting vertices and distinct ending vertices.
Writing \(U\) and \(I\) for the unions of their interiors
and middle blocks, respectively, we may choose these paths so that
\[
|N^\sigma(v)\cap U|\le \eta d^\sigma(v)
\]
for every pair \((v,\sigma)\in V(T)\times\{+,-\}\)
satisfying one of the following conditions.
\begin{enumerate}[label=(\roman*),ref=\roman*]
\item\label{eq:loss-Z} \(v\in Z\) and \(\sigma\in\{+,-\}\).
\item\label{eq:loss-boundary} \((v,\sigma)\) is a checked pair
of a selected path.
\item\label{eq:loss-external} \(v\) is external and
\(N^\sigma(v)\cap I=\varnothing\).
\end{enumerate}
\end{lemma}

Before proving Lemma~\ref{lem:select}, we establish
an auxiliary claim to deal with
condition~\eqref{eq:loss-external}.

We shall sample paths independently with probability
\(p\coloneqq \rho/M\) and then discard some of them.
For each \(v\in V(T)\) and \(\sigma\in\{+,-\}\),
we assign to each candidate path \(P\) the weight
\[
w_{v,\sigma}(P)
\coloneqq \frac{|N^\sigma(v)\cap\Int(P)|}{d^\sigma(v)}.
\]
Since the candidate paths have pairwise disjoint
interiors, we have
\(\sum_{P\in\mathcal P}w_{v,\sigma}(P)\le 1\).

Let \(v\) be an external vertex. Even if
\(N^\sigma(v)\) meets the middle block of some sampled
path, all such paths may subsequently be discarded.
We therefore need to control the total weight of
the sampled paths \(P\) with
\(N^\sigma(v)\cap I_P=\varnothing\).

\begin{claim}\label{clm:external-selection}
Let \(\mathcal A\subseteq\mathcal P\) and let \(\mathcal S\)
be obtained by sampling each path in \(\mathcal A\)
independently with probability \(p\).
Then there is a random subfamily
\(\mathcal R\subseteq\mathcal S\) with
\(\E|\mathcal R|\le \rho r/32\) such that for every
external vertex \(v\) and every \(\sigma\in\{+,-\}\),
\[
\sum_{\substack{P\in\mathcal S\setminus\mathcal R\\
N^\sigma(v)\cap I_P=\varnothing}}
w_{v,\sigma}(P)\le\eta.
\]
\end{claim}

\begin{proof}
For each external vertex \(v\) and each
\(\sigma\in\{+,-\}\), put
\[
\mathcal A_{v,\sigma}
\coloneqq \{P\in\mathcal A:N^\sigma(v)\cap I_P=\varnothing\}
\quad\text{and}\quad
\mathcal S_{v,\sigma}
\coloneqq \mathcal S\cap\mathcal A_{v,\sigma}.
\]
Then \(\mathcal S_{v,\sigma}\) is obtained by sampling
each path in \(\mathcal A_{v,\sigma}\) independently
with probability \(p\).

We carry out the following procedure separately for
each pair \((v,\sigma)\). Initially, all paths in
\(\mathcal S_{v,\sigma}\) are unmarked.
If the total
weight of the unmarked paths exceeds \(\eta\), we
choose an unmarked path of maximum weight and mark it.
We repeat this process until the total weight of
the unmarked paths is at most \(\eta\).
Let \(\mathcal R_{v,\sigma}\) be the set of paths
marked for \((v,\sigma)\) and put
\[
\mathcal R\coloneqq \bigcup_{v,\sigma}\mathcal R_{v,\sigma}.
\]
Since \(\mathcal R_{v,\sigma}\subseteq\mathcal R\)
for every \((v,\sigma)\) and all weights are
nonnegative, \(\mathcal R\) satisfies the required
inequality. Thus, it remains to show that
\(\E|\mathcal R|\le \rho r/32\).

For each \(P\in\mathcal A_{v,\sigma}\), it follows
from~\eqref{eq:middleloss} that
\[
w_{v,\sigma}(P)
\le \frac{|\Int(P)\setminus I_P|}{d^\sigma(v)}
\le \frac{56k}{d^\sigma(v)}.
\]
We now group the pairs \((v,\sigma)\) according
to \(d^\sigma(v)\).
Since \(d^\sigma(v)\ge m=C_0Mk\),
it suffices to consider, for each integer \(j\ge C_0M\),
the pairs satisfying \(jk\le d^\sigma(v)<(j+1)k\).
By~\eqref{eq:degreecount}, there are at most
\(2(2(j+1)k+1)\le 6(j+1)k\) such pairs.
For each such pair, the weight of each path under
consideration is at most \(56/j\).
Since \(j\ge C_0M\ge 56\) and \(p\le e^{-2/\eta}\),
it follows from Lemma~\ref{lem:deletion} with
\(a=56/j\) that
\[
\E|\mathcal R_{v,\sigma}|
\le (\lceil j/56\rceil+2)p^{\eta j/112}.
\]
Summing over all pairs \((v,\sigma)\), we obtain
\[
\E|\mathcal R|
\le \sum_{v,\sigma}\E|\mathcal R_{v,\sigma}|
\le 6k\sum_{j\ge C_0M}
(j+1)(\lceil j/56\rceil+2)p^{\eta j/112}.
\]
Since \(M\) is fixed and \(0<p<1\), the series
converges. Thus, for sufficiently large \(C_0\),
\[
\sum_{j\ge C_0M}
(j+1)(\lceil j/56\rceil+2)p^{\eta j/112}
\le \frac{\rho B}{192}.
\]
It follows that
\(\E|\mathcal R|\le 6k\cdot\rho B/192
=\rho r/32\), as required.
\end{proof}

\begin{proof}[Proof of Lemma~\ref{lem:select}]
Put \(\tau\coloneqq \eta/8\). Before sampling, discard every path
meeting \(K\) and every path \(P\) with \(w_{z,\sigma}(P)>\tau\)
for some \(z\in Z\) and sign \(\sigma\). At most \(|K|\)
paths meet \(K\), and for each pair \((z,\sigma)\) at most
\(1/\tau\) paths have weight greater than \(\tau\).
By Lemma~\ref{lem:sets} and Claim~\ref{lem:K}, we discard at most
\[
|K|+2|Z|/\tau
\le r\bigl(74\sqrt M+2(2c+74\sqrt M)/\tau\bigr)
\le N/4
\]
paths for sufficiently large \(M\), since \(N=rM\).

Let \(\mathcal A\) be the family of remaining candidate
paths, so that \(|\mathcal A|\ge 3N/4\).
We choose \(\mathcal S\subseteq
\mathcal A\) at random by including each path
independently with probability \(p\).
Let \(U'\) be the union of the interiors of the
paths in \(\mathcal S\).
We apply the following four
rules separately to \(\mathcal S\), marking paths
for deletion.
For each \(i\in[4]\), let \(\mathcal L_i\)
be the set of paths marked by Rule~\(i\).
All marked paths are deleted only after the four
rules have been applied.

\smallskip
\noindent\textbf{Rule 1 (endpoints).}
Mark both paths of each pair in \(\mathcal S\) having
the same starting vertex or the same ending vertex. There are at most \(2r\binom M2\) such pairs in
\(\mathcal A\), and both paths of a given pair are sampled
with probability \(p^2\). Thus
\(\E|\mathcal L_1|\le4r\binom M2p^2\le2\rho^2r\).

\smallskip
\noindent\textbf{Rule 2 (vertices of \(Z\)).}
For each \(z\in Z\) and sign \(\sigma\), mark paths in
\(\mathcal S\) one at a time in nonincreasing order of
\(w_{z,\sigma}\) until those unmarked for this pair have
total weight at most \(\eta\).
Since each weight is at most \(\tau\), applying
Lemma~\ref{lem:deletion} with \(a=\tau\) and summing
over all \(2|Z|\) pairs gives
\[
\E|\mathcal L_2|
\le 2|Z|(\lceil 1/\tau\rceil+2)p^4,
\]
where \(\eta/(2\tau)=4\).

\smallskip
\noindent\textbf{Rule 3 (checked pairs).}
Mark \(P\in\mathcal S\) if
\(|N^\sigma(v)\cap U'|>\eta d^\sigma(v)\) for some checked
pair \((v,\sigma)\) of \(P\).

Fix \(P\in\mathcal A\) and a checked pair \((v,\sigma)\)
of \(P\). Put \(d\coloneqq d^\sigma(v)\).
Conditional on \(P\in\mathcal S\), the path \(P\)
contributes at most one neighbor by~\eqref{eq:boundary}.
Since the paths in \(\mathcal A\) have pairwise disjoint
interiors and are sampled independently, the other
paths contribute at most \(pd\) in expectation.
As \(pd\ge pm\ge40\rho r>1\), Markov's inequality gives
\[
\Prob\bigl(|N^\sigma(v)\cap U'|>\eta d\mid P\in\mathcal S\bigr)
\le\frac{1+pd}{\eta d}\le\frac{2p}{\eta}.
\]
Since each candidate path has at most four checked
pairs, the union bound gives
\(\Prob(P\in\mathcal L_3\mid P\in\mathcal S)
\le 8p/\eta\).
Consequently,
\[
\E|\mathcal L_3|
=\sum_{P\in\mathcal A}\Prob(P\in\mathcal L_3)
\le |\mathcal A|p\cdot\frac{8p}{\eta}
\le \frac{8Np^2}{\eta}.
\]

\smallskip
\noindent\textbf{Rule 4 (external vertices).}
Apply Claim~\ref{clm:external-selection} to \(\mathcal A\)
and \(\mathcal S\), and put
\(\mathcal L_4\coloneqq\mathcal R\).
Then \(\E|\mathcal L_4|\le\rho r/32\).

\smallskip
Let \(\mathcal L\coloneqq \bigcup_{i=1}^4\mathcal L_i\).
Since \(N=rM\), \(p=\rho/M\) and
\(|Z|\le r(2c+74\sqrt M)\), it follows from
Rules~1--3 that
\[
\sum_{i=1}^3\E|\mathcal L_i|
\le 2\rho^2r+O\left(\frac{r}{M}\right)
\le \frac{\rho r}{32},
\]
where the last inequality holds for sufficiently
large \(M\), since \(2\rho<1/32\).
Together with Rule~4, this implies that
\(\E|\mathcal L|
\le \sum_{i=1}^4\E|\mathcal L_i|
\le \rho r/16\).
Since \(|\mathcal A|\ge3N/4\), we have
\[
\E|\mathcal S\setminus\mathcal L|
=p|\mathcal A|-\E|\mathcal L|
\ge \frac{3\rho r}{4}-\frac{\rho r}{16}
>126k,
\]
where the last inequality follows from \(\rho B/4>126\).
Thus there exists a choice of \(\mathcal S\) such
that \(|\mathcal S\setminus\mathcal L|\ge 126k\).
Choose an arbitrary subfamily
\(\mathcal P'\subseteq\mathcal S\setminus\mathcal L\)
of size exactly \(126k\), and let \(U\) and \(I\) be
the unions of the interiors and middle blocks of the paths
in \(\mathcal P'\), respectively.

Since \(\mathcal P'\subseteq\mathcal A\), every path
in \(\mathcal P'\) avoids \(K\).
By Rule~1, these paths
have distinct starting vertices and distinct ending vertices.
Rules~2 and~3 give \eqref{eq:loss-Z} and
\eqref{eq:loss-boundary}, respectively, since the
weights are nonnegative and \(U\subseteq U'\). For \eqref{eq:loss-external}, let \(v\) be an external
vertex and let \(\sigma\in\{+,-\}\) be such that
\(N^\sigma(v)\cap I=\varnothing\).
Then \(N^\sigma(v)\cap I_P=\varnothing\) for every
\(P\in\mathcal P'\).
Since \(\mathcal P'\subseteq
\mathcal S\setminus\mathcal R\), it follows from
Claim~\ref{clm:external-selection} that
\[
\frac{|N^\sigma(v)\cap U|}{d^\sigma(v)}
=\sum_{P\in\mathcal P'} w_{v,\sigma}(P)
\le \sum_{\substack{P\in\mathcal S\setminus\mathcal R\\
  N^\sigma(v)\cap I_P=\varnothing}}
    w_{v,\sigma}(P)
\le \eta.
\]
This completes the proof.
\end{proof}

\subsection{Coloring of the vertices and construction of the partition}\label{sec:bipartition}

Fix a family of \(126k\) paths as in Lemma~\ref{lem:select}
and call its members the \emph{retained paths}.
We keep the
notation \(U\) and \(I\) of that lemma. To construct the groups
in Lemma~\ref{lem:join}, we must control the parity of the
alternating routes and leave room for both colors in each
end block of a retained long path.

\begin{lemma}\label{lem:routes}
The coloring of \(K\) extends to \(D\cup K\cup U\) so that
there are \(18k\) pairwise vertex-disjoint groups satisfying
the endpoint color conditions, with \(3k\) groups of each
of the six types. Moreover, each end block of every
retained long path contains at least \(k\) vertices
of each color.
\end{lemma}

\begin{proof}
We partition the \(126k\) retained paths into \(18k\)
batches of seven paths each and assign \(3k\) batches
to each of the six types. From each batch we shall
construct a route of the assigned type.

An alternating route must have odd order if the
prescribed endpoint colors are the same and even
order otherwise.
Since each batch consists of seven
paths, it contains either at least three short paths
or at least five long paths.
We consider the following
two cases.

\smallskip
\noindent\textbf{Case 1.
The batch contains at least three short paths.}
For a monochromatic route, we take any short path.
For an alternating route, we take a short path of
the required parity if possible. Otherwise, choose
two short paths \(P\) and \(Q\), labelled so that
their first internal vertices \(u\) and \(v\),
respectively, satisfy \(u\to v\).
We follow \(P\) to \(u\), take the arc \(u\to v\)
and follow \(Q\) from \(v\) to its end.
The resulting route has order \(|V(Q)|+1\) and
hence has the required parity.

\smallskip
\noindent\textbf{Case 2.
The batch contains at least five long paths.}
Choose five long paths \(P_1,\ldots,P_5\).
If an alternating route is required and one of these
paths has the required parity, we take it.
In all other cases, we construct a route by joining
segments of three of these paths.

Put \(d\coloneqq 2k+7\).
For each \(h\in[5]\), let
\(\beta_h\) be the \(d\)th internal vertex of \(P_h\)
counting from its end. In the subtournament induced by
\(\{\beta_1,\ldots,\beta_5\}\), there are at least two vertices
with out-degree at least two. Otherwise, the sum
of the out-degrees would be at most
\(4+4\cdot 1=8<\binom{5}{2}\), a contradiction. Choose two such vertices \(\beta_i,\beta_j\) and let
\(\{q_i,q_j\}=\{d,d+1\}\).
For each \(h\in\{i,j\}\),
let \(\alpha_h\) be the \(q_h\)th internal vertex
of \(P_h\) counting from its start.
Interchanging \(i\) and \(j\) if necessary, we may
assume that \(\alpha_i\to\alpha_j\).
Since \(\beta_j\) has at least two out-neighbors in
\(\{\beta_1,\ldots,\beta_5\}\), there exists
\(\ell\in[5]\setminus\{i,j\}\) such that
\(\beta_j\to\beta_\ell\).

Let \(s_j\coloneqq |\Int(P_j)|\).
Since \(s_j\ge 2h_0+9\),
we have \(q_j\le d+1<s_j-d+1\), so \(\alpha_j\)
precedes \(\beta_j\) on \(P_j\).
Using the arcs \(\alpha_i\to\alpha_j\) and
\(\beta_j\to\beta_\ell\), we join the prefix of
\(P_i\) ending at \(\alpha_i\), the segment of
\(P_j\) from \(\alpha_j\) to \(\beta_j\), and the
suffix of \(P_\ell\) starting at \(\beta_\ell\)
(see Figure~\ref{fig:route-coloring}(a)).
The resulting route has order
\[
2+q_i+(s_j-d+2-q_j)+d
=|V(P_j)|+2+q_i-q_j.
\]
Since \(\{q_i,q_j\}=\{d,d+1\}\), the resulting route
has parity opposite to that of \(P_j\).
In the alternating case, none of the five paths
has the required parity, so the resulting route does.

\smallskip
We color each route and its endpoint sets according
to its assigned type and the endpoint color conditions
(see Figure~\ref{fig:route-coloring}(b)).
The resulting groups are pairwise vertex-disjoint
since the retained paths have pairwise disjoint
interiors outside \(D\) and distinct starting and ending
vertices, and the endpoint sets are pairwise disjoint.
Moreover, all groups avoid \(K\) by
Lemma~\ref{lem:select} and \(K\cap D=\varnothing\). So, 
it remains to ensure that each end block of every
retained long path contains at least \(k\) vertices
of each color.

If a long path is used in full, then it is alternating,
so both of its end blocks already satisfy this
requirement. Otherwise, at most one segment of the
path is used. A prefix or suffix contains at most
\(d+1\le h_0-k\) internal vertices, while a middle
segment leaves at least \(d-1\ge k\) vertices
uncolored in each end block.
Thus each end block
of a long path not used in full contains at least
\(k\) uncolored vertices. Since \(h_0\ge 2k\), we can extend the coloring of
each such end block so that it contains at least
\(k\) vertices of each color.
We color all remaining
uncolored vertices of \(D\cup U\) arbitrarily.
\end{proof}

\begin{figure}
\centering
\definecolor{routeRed}{HTML}{A62436}
\definecolor{routeBlue}{HTML}{1C5993}

\begin{tikzpicture}[
  font=\small, inner sep=1.5pt,
  original/.style={black!32, line width=.45pt},
  chosen/.style={
    line width=.95pt,
    -{Stealth[length=5.4pt,width=4.5pt]},
    shorten >=2pt
  },
  link/.style={
    line width=.5pt,
    -{Stealth[length=4pt,width=3.4pt]},
    shorten <=2.6pt, shorten >=3pt
  },
  red dot/.style={fill=routeRed},
  blue dot/.style={
    draw=routeBlue, fill=white, line width=.9pt
  }
]


\foreach \x/\side in {1.05/Left,6.95/Right}{
  \fill[black!6] (\x,-.1) rectangle ++(4,3.1);
  \node at ({\x+2},3.33) {\strut\side\ block};
}

\foreach \y/\p in {2.45/i,1.45/j,0.45/\ell}{
  \node[anchor=east] at (.54,\y) {$P_{\p}$};
  \draw[original] (.8,\y) -- (11.2,\y);

  \foreach \x in {.8,11.2}
    \fill[black!40] (\x,\y) circle (1.15pt);
}

\coordinate (s)  at (0.8,2.45);
\coordinate (ai) at (3.35,2.45);
\coordinate (aj) at (4.35,1.45);
\coordinate (bj) at (7.65,1.45);
\coordinate (bl) at (8.65,0.45);
\coordinate (t)  at (11.2,0.45);

\foreach \u/\v in {s/ai,ai/aj,aj/bj,bj/bl,bl/t}
  \draw[chosen] (\u) -- (\v);

\foreach \p in {s,ai,aj,bj,bl,t}
  \fill (\p) circle (1.8pt);

\node[above=2pt] at (ai) {$\alpha_i$};
\node[below=2pt] at (aj) {$\alpha_j$};
\node[above=2pt] at (bj) {$\beta_j$};
\node[below=2pt] at (bl) {$\beta_\ell$};

\node at (6,-.49) {(a) Joining three long paths};


\begin{scope}[
  yshift=-13mm,
  text height=1.65ex,
  text depth=.45ex
]

  \node[anchor=west] at (0,0) {Route type};
  \node at (3.5,0)  {$B_j\setminus\{b_j\}$};
  \node at (4.9,0)  {$b_j$};
  \node at (7.15,0) {Route $R$};
  \node at (9.4,0)  {$a_i$};
  \node at (10.8,0) {$A_i\setminus\{a_i\}$};

  \draw[black!35, line width=.4pt]
    (0,-.29) -- (12,-.29);

  \foreach \y/\type in {
    -.73/Monochromatic,
    -1.48/Alternating
  }{
    \node[anchor=west] at (0,\y) {\type};

    \node[routeRed] at (10.8,\y) {red};

    \foreach \n in {0,...,4}
      \draw[link]
        ({4.9+.9*\n},\y) -- ++(.9,0);
  }

  \node[routeRed]  at (3.5,-.73)  {red};
  \node[routeBlue] at (3.5,-1.48) {blue};

  \foreach \n in {0,...,5}
    \fill[red dot]
      ({4.9+.9*\n},-.73) circle (2.25pt);

  \foreach \n in {0,2,4}
    \fill[red dot]
      ({4.9+.9*\n},-1.48) circle (2.25pt);

  \foreach \n in {1,3,5}
    \draw[blue dot]
      ({4.9+.9*\n},-1.48) circle (2.05pt);

  \node at (6,-2.15)
    {(b) Coloring a route and its endpoint sets};

\end{scope}

\end{tikzpicture}

\ifdefined\NextLinkTarget
  \NextLinkTarget{figure.route-coloring}
\fi

\caption{In (a), \(q_i=d\) and \(q_j=d+1\).
The diagonal arcs join a prefix of \(P_i\),
a segment of \(P_j\) and a suffix of \(P_\ell\).
In (b), filled and open circles represent red
and blue vertices, respectively.}
\label{fig:route-coloring}
\end{figure}

Fix the coloring of \(D\cup K\cup U\) given by
Lemma~\ref{lem:routes} and put \(F\coloneqq D\cup H\).
Since \(H\) and \(U\) consist of internal vertices of
candidate paths and \(n\ge 8tm+1\),
\eqref{eq:constant-requirements} and~\eqref{eq:total-interiors} give
\begin{equation}\label{eq:precolored}
|F\cup U|\le |D|+\sum_{P\in\mathcal P}|\Int(P)|
\le \frac{m}{8}+\frac{n-|D|}{4t}<\frac{n}{2t}.
\end{equation}

We shall color at most \(n/(2t)\)
additional vertices outside \(F\cup U\) so that every
extension of the coloring to \(V(T)\) satisfies the conditions of
Lemma~\ref{lem:join}.

Lemma~\ref{lem:support} allows us to use a common
set of out-neighbors for the candidate paths starting
at each \(b_j\) and a common set of in-neighbors for
those ending at each \(a_i\). For \(i,j\in[r]\), put
\begin{align*}
W^+(b_j)&\coloneqq N^+(b_j)\setminus
(F\cup U\cup E^+\cup J_{b_j}),\\
W^-(a_i)&\coloneqq N^-(a_i)\setminus
(F\cup U\cup E^-\cup J_{a_i}).
\end{align*}
For every candidate path \(P=b_ju_1\cdots u_sa_i\),
we have \(W^+(b_j)\subseteq N^+(u_h)\) for \(h\ge 3\)
and \(W^-(a_i)\subseteq N^-(u_h)\) for \(h\le s-2\).
By Observation~\ref{obs:safety}(i), the vertices of
\(W^+(b_j)\) are positive-safe and those of \(W^-(a_i)\)
are negative-safe as soon as they are colored.

For every other pair \((v,\sigma)\) satisfying one
of the conditions (i)--(iii) in Lemma~\ref{lem:select},
put
\[
W^\sigma(v)\coloneqq
\begin{cases}
N^\sigma(v)\setminus(F\cup U),
    & \text{if }v\in X\cup Y,\\
N^\sigma(v)\setminus(F\cup U\cup E^\sigma),
    & \text{otherwise}.
\end{cases}
\]
For \(v\in X\cup Y\), we may have
\(d^\sigma(v)<\delta^\sigma\), which is why we do
not exclude \(E^\sigma\) from \(W^\sigma(v)\)
in this case.

\begin{claim}\label{lem:tests}
We can color at most \(n/(2t)\) vertices outside
\(F\cup U\) so that each \(W^\sigma(v)\) contains
at least \(k\) vertices of each color.
\end{claim}

\begin{proof}
We first show that \(|W^\sigma(v)|>d^\sigma(v)/2\)
for every pair \((v,\sigma)\) under consideration.
Fix such a pair and put \(d\coloneqq d^\sigma(v)\).
By Lemma~\ref{lem:select}, we have
\(|N^\sigma(v)\cap U|\le\eta d\).
If \(v\notin X\cup Y\), then \(d\ge\delta^\sigma\),
so Lemma~\ref{lem:sets} gives
\(|E^\sigma|\le\varepsilon\delta^\sigma
\le\varepsilon d\).
Moreover, \(|D|\le 2rc\), \(|H|\le 4N\) and the sets
\(J_{b_j}\) and \(J_{a_i}\) in Lemma~\ref{lem:support}
each have size at most \(N\). Hence
\(|F|+N\le 2rc+5N\le m/8\le d/8\)
by~\eqref{eq:constant-requirements}.
By the definition of \(W^\sigma(v)\), we obtain
\begin{align*}
|W^\sigma(v)|
&\ge d-|N^\sigma(v)\cap U|-|F|-N-\varepsilon d\\
&\ge \left(1-\eta-\varepsilon-\frac18\right)d
>\frac d2.
\end{align*}

We now color each vertex outside \(F\cup U\)
independently red with probability \(1/(8t)\) and blue
with probability \(1/(8t)\), leaving it uncolored
otherwise. Let \(L_0\) be the number of vertices
colored in this step. Since \(\E L_0\le n/(4t)\),
Markov's inequality gives
\(\Prob(L_0>n/(2t))\le 1/2\).

For either fixed color, let \(L\) be the number of
vertices of this color in \(W^\sigma(v)\). Since
\(d\ge 4tm\), we have
\(\mu\coloneqq \E L=|W^\sigma(v)|/(8t)>d/(16t)
\ge m/4\ge 2k\).
The Chernoff bound gives
\[
\Prob(L<k)\le\Prob(L\le\mu/2)
\le e^{-\mu/8}\le e^{-d/(128t)}.
\]
For each integer \(j\ge 4m\), there are at most
\(2(2(j+1)t+1)\le 6(j+1)t\) pairs \((v,\sigma)\)
with \(jt\le d^\sigma(v)<(j+1)t\) by~\eqref{eq:degreecount}.
Taking the union bound over all such pairs and both
colors, we find that the probability of failure for
some neighborhood is at most
\[
12t\sum_{j\ge 4m}(j+1)e^{-j/128}
=O\bigl(tm e^{-m/32}\bigr)=o(1),
\]
since \(t\le e^k\le e^{m/56}\).
Thus both conditions hold with probability
at least \(1/2-o(1)>0\).
\end{proof}

\Needspace{9\baselineskip}
Extend the coloring of \(D\cup K\cup U\) given by
Lemma~\ref{lem:routes} by coloring at most \(n/(2t)\)
vertices outside \(F\cup U\) as in Claim~\ref{lem:tests}.
By~\eqref{eq:precolored}, fewer than \(n/t\) vertices
have been colored altogether.

\begin{claim}\label{lem:extend}
In any extension of this coloring to \(V(T)\), every
vertex is safe in both signs.
\end{claim}

\begin{proof}
Color the remaining vertices arbitrarily.
For each pair \((v,\sigma)\)
under consideration with \(v\notin X\cup Y\),
\(W^\sigma(v)\) contains at least \(k\) vertices of each
color, all safe in sign \(\sigma\) by
Observation~\ref{obs:safety}(i).
By part~(ii) of the
same observation, any vertex \(u\) with
\(W^\sigma(v)\subseteq N^\sigma(u)\) is safe in sign
\(\sigma\).

Consider first a candidate path \(P=b_ju_1\cdots u_sa_i\).
Since \(b_j,a_i\notin X\cup Y\), Lemma~\ref{lem:support}
allows us to use \(W^+(b_j)\) to establish positive
safety for each \(u_h\) with \(h\ge 3\) and
\(W^-(a_i)\) to establish negative safety for each
\(u_h\) with \(h\le s-2\).
Thus every internal
vertex outside \(H\) is safe in both signs.
On a retained path, the remaining pairs
\((u_h,\sigma)\) are precisely the checked pairs.
Since \(u_h\notin X\cup Y\), we may use
\(W^\sigma(u_h)\) for each such pair.
Hence every vertex of \(U\) is safe in both signs.

Now let \(v\) be an external vertex and fix
\(\sigma\in\{+,-\}\).
If \(N^\sigma(v)\cap I=\varnothing\),
we use \(W^\sigma(v)\) as above.
Otherwise, Lemma~\ref{lem:block} implies that
\(N^\sigma(v)\) contains an entire end block of a retained
long path.
By Lemma~\ref{lem:routes}, this block contains
at least \(k\) vertices of each color.
Since the block
lies in \(U\), all its vertices are safe in both signs.
In either case, \(v\) is safe in sign \(\sigma\).

Every vertex outside \(F\cup U\) is either external or
an internal vertex outside \(H\), and hence is safe in
both signs. For \(z\in Z=D\cup K\) and \(\sigma\in\{+,-\}\),
all vertices of \(W^\sigma(z)\) lie outside \(F\cup U\).
Claim~\ref{lem:tests} and Observation~\ref{obs:safety}(ii)
therefore give safety in both signs for every vertex of \(Z\). So, it remains to consider the vertices in
\(H\setminus(K\cup U)\).

By Claim~\ref{lem:K},
each such vertex has at least \(k\) in-neighbors and
at least \(k\) out-neighbors of each color in \(K\).
Since every vertex of \(K\) is safe in both signs,
Observation~\ref{obs:safety}(ii) gives the same
conclusion for each of these remaining vertices.
\end{proof}

\Needspace{7\baselineskip}
\begin{proof}[Completion of the proof of Theorem~\ref{thm:main}]
Let \(n_1,n_2\) be integers with \(n_1+n_2=n\) and
\(n_1,n_2\ge n/t\). Since fewer than \(n/t\) vertices
have been colored, we may color the remaining vertices
so that exactly \(n_1\) vertices are red and \(n_2\)
are blue. By Lemma~\ref{lem:routes} and Claim~\ref{lem:extend},
the resulting coloring satisfies both conditions of
Lemma~\ref{lem:join}. Thus the two color classes give
the required partition.

Since all the estimates are uniform in \(n\) and in
\(t\) for \(2\le t\le e^k\), there exists an absolute
positive integer \(k_0\) such that
\(h_t(k)\le 4C_0Mtk\) for all \(k\ge k_0\) and
\(2\le t\le e^k\). For arbitrary integers \(k\ge 1\) and \(t\ge 2\), put
\(q\coloneqq\max\{k,k_0,\lceil\log t\rceil\}\).
Since \(q\ge k_0\) and \(t\le e^q\), the above bound
applies to \(h_t(q)\). Moreover, every strongly
\(q\)-connected digraph is strongly \(k\)-connected.
Hence
\[
h_t(k)\le h_t(q)\le 4C_0Mtq
=O\bigl(t(k+\log t)\bigr).
\]
Taking \(t=3\) gives \(h(k)\le h_3(k)=O(k)\).
Together with the lower bounds in
Subsection~\ref{sec:lower}, this completes the proof.
\end{proof}

\section{Concluding remarks}\label{sec:remarks}

Theorem~\ref{thm:main} determines the order of magnitude of
\(h(k)\). In the first construction in Subsection~\ref{sec:lower},
each of the three subdigraphs would have to contain at least
\(k\) arcs from \(A\) to \(B\), whereas there are only \(3k-1\)
such arcs. It would be interesting to know whether this
construction gives the correct leading term, that is, whether
\(h(k)=(3+o(1))k\).

A similar question arises when the orders of the two parts
are prescribed. The first two constructions in
Subsection~\ref{sec:lower} give \(h_t(k)\ge\max\{3,t\}k\).
For each fixed integer \(t\ge 2\), is it true that
\(h_t(k)=(\max\{3,t\}+o(1))k\) as \(k\to\infty\)?

\section*{Declaration of generative AI use}

After developing the main proof strategy for the linear
upper bound on \(h(k)\), the author used ChatGPT (OpenAI)
to assist in the further development of this work.
ChatGPT suggested a construction for the lower bound
and assisted in developing the proof for bipartitions
with prescribed orders. It also assisted in preparing
the figures and editing the manuscript.
The author has independently verified all mathematical
arguments and proofs and takes full responsibility for
the contents of the manuscript.

\end{document}